\documentclass[10pt]{article}
\usepackage{cite}
\usepackage{mathrsfs}
\usepackage{amsfonts}
\usepackage{amsmath}
\usepackage{amsfonts,amssymb}
\usepackage{dsfont}
\usepackage{curves}
\usepackage{mathrsfs}
\usepackage{pifont}
\usepackage{amssymb}
\allowdisplaybreaks

\numberwithin{equation}{section}

\date{}

\def\BigRoman{\uppercase\expandafter{\romannumeral\number\count 255 }}
\def\Romannumeral{\afterassignment\BigRoman\count255=}

\begin{document}
\title{Distance spectral radii for the existence of matching-$k$-covers in graphs and bipartite graphs
}
\author{\small Sizhong Zhou$^{1}$\footnote{Corresponding author. E-mail address: zsz\_cumt@163.com (S. Zhou)}, Qiuxiang Bian$^{1}$, Hongxia Liu$^{2}$\\
\small $1$. School of Science, Jiangsu University of Science and Technology,\\
\small Zhenjiang, Jiangsu 212100, China\\
\small $2$. School of Mathematics and Information Science, Yantai University,\\
\small Yantai, Shandong 264005, China\\
}

\maketitle
\begin{abstract}
\noindent Let $G$ be a connected graph. The distance matrix of $G$ is denoted by $\mathcal{D}(G)$. The largest eigenvalue of $\mathcal{D}(G)$ is said to be the distance spectral radius of $G$, and written
as $\mu(G)$. A collection of $k$ matchings whose union covers all vertices of a graph $G$ is called a matching-$k$-cover of $G$. In particular, a matching-1-cover is precisely a perfect matching, and so
the concept of matching-$k$-cover is a generalization of that of perfect matching. In this paper, we first provide a distance spectral radius condition for a connected graph to possess a matching-$k$-cover.
Then we determine a distance spectral radius condition for the existence of a matching-$k$-cover in a connected balanced bipartite graph. Our main results generalize Zhang and Lin's previous results
[Discrete Appl. Math. 304 (2021) 315--322].
\\
\begin{flushleft}

(2020) Mathematics Subject Classification: 05C50, 05C70
\end{flushleft}
\end{abstract}

\section{Introduction}

All graphs considered here are undirected and simple. Let $G$ be a graph with vertex set $V(G)$ and edge set $E(G)$. The number of vertices in $G$ is called its order. For $v\in V(G)$, the neighborhood and the
degree of $v$ in $G$ are denoted by $N_G(v)$ and $d_G(v)$, respectively. For a subset $S\subseteq V(G)$, let $N_G(S)=\bigcup\limits_{v\in S}N_G(v)$. The subgraph of $G$ induced by $S$ is denoted by $G[S]$, and
write $G-S=G[V(G)\setminus S]$. An independent set of $G$ is a subset of $V(G)$ in which no two vertices are adjacent. The star and the complete graph of order $n$ are denoted by $K_{1,n-1}$ and $K_n$, respectively.
For two vertex-disjoint graphs $G_1$ and $G_2$, let $G_1\cup G_2$ and $G_1\vee G_2$ respectively denote the union and the join of $G_1$ and $G_2$.

For $v_i,v_j\in V(G)$, the distance between $v_i$ and $v_j$ is the length of a shortest path from $v_i$ to $v_j$ in $G$, and written as $d_{ij}$. In particular, $d_{ii}=0$. We define the distance matrix of $G$
as $\mathcal{D}(G)=(d_{ij})_{n\times n}$. The eigenvalues of $\mathcal{D}(G)$ are called the distance eigenvalues of $G$, and the largest one of them, denoted by $\mu(G)$, is said to be the distance spectral
radius of $G$. For some results on the distance spectral radius, we refer the reader to \cite{AH,E,I,HP,Zs,ZBS,Zs3,LZ,LLCL}.

A matching in $G$ is a set of pairwise nonadjacent edges. A matching of $G$ is called a perfect matching if it covers all vertices of $G$. Let $k$ be a positive integer. A matching-$k$-cover of $G$ is a collection
of $k$ matchings so that their union covers all vertices of $G$. In particular, a matching-1-cover is precisely a perfect matching. Hence, the concept of matching-$k$-cover is a generalization of that of perfect
matching.

O \cite{Os} established a connection between the adjacency spectral radius and perfect matchings in graphs. Zhao, Huang and Wang \cite{ZHW} gave an $A_{\alpha}$-spectral radius condition for the existence of a
perfect matching in a graph. Some spectral conditions for a binding (or tough) graph to have a perfect matching were studied by some scholars \cite{FL,ZL2,Zs2,WZ,LFS}. Zhou \cite{Zs1} proposed a sufficient
condition based on the adjacency spectral radius for a graph to possess a perfect matching with a given property. Ait Ferhat et al. \cite{AKSS} provided a necessary and sufficient condition for a graph to have
a matching-$k$-cover for $k\geq2$. Applying the above result, Shang, Zhang and Wang \cite{SZW} posed an adjacency spectral radius condition for the existence of matching-$k$-covers in graphs, and Pan and Zhou
\cite{PZ} obtained an $A_{\alpha}$-spectral radius condition for graphs to possess matching-$k$-covers.

Zhang and Lin \cite{ZL1} created a relationship between the distance spectral radius and perfect matchings in graphs.

\medskip

\noindent{\textbf{Theorem 1.1}} (Zhang and Lin \cite{ZL1}). Let $n\geq4$ be an even integer and $G$ be a connected graph of order $n$.

(\romannumeral1) For $n\leq8$, if $\mu(G)\leq\mu(K_{\frac{n}{2}-1}\vee(\frac{n}{2}+1)K_1)$, then $G$ has a perfect matching unless $G=K_{\frac{n}{2}-1}\vee(\frac{n}{2}+1)K_1$.

(\romannumeral2) For $n\geq10$, if $\mu(G)\leq\mu(K_1\vee(K_{n-3}\cup2K_1))$, then $G$ has a perfect matching unless $G=K_1\vee(K_{n-3}\cup2K_1)$.

\medskip

Motivated by Theorem 1.1, it is natural and interesting to ask for an analogous spectral condition that ensures the existence of a matching-$k$-cover in a graph. In this paper, we provide a distance spectral
radius condition for a graph to possess a matching-$k$-cover. This result generalizes Theorem 1.1 from a perfect matching to a matching-$k$-cover.

\medskip

\noindent{\textbf{Theorem 1.2.}} Let $k\geq2$ be an integer, and let $G$ be a connected graph of order $n$ with $n\geq k+2$.

(\romannumeral1) For $k=2$ and $n\neq7$, or $k=3$ and $n\neq9$, or $k\geq4$, if $\mu(G)\leq\mu(K_1\vee((k+1)K_1\cup K_{n-k-2}))$, then $G$ contains a matching-$k$-cover unless $G=K_1\vee((k+1)K_1\cup K_{n-k-2})$.

(\romannumeral2) For $k=3$ and $n=9$, if $\mu(G)\leq\mu(K_2\vee7K_1)$, then $G$ contains a matching-3-cover unless $G=K_2\vee7K_1$.

(\romannumeral2) For $k=2$ and $n=7$, if $\mu(G)\leq\mu(K_2\vee5K_1)$, then $G$ contains a matching-2-cover unless $G=K_2\vee5K_1$.

\medskip

Let $G$ be a bipartite graph with bipartition $(A,B)$. A connected bipartite graph with bipartition $(A,B)$ is balanced if $|A|=|B|$. For two given bipartite graphs $G_1$ with bipartition $(A_1,B_1)$ and $G_2$ with
bipartition $(A_2,B_2)$, we denote by $G_1\nabla G_2$ the graph derived from $G_1\cup G_2$ by adding all possible edges between $A_2$ and $B_1$.

Zhang and Lin \cite{ZL1} provided a distance spectral radius condition for the existence of a perfect matching in a connected balanced bipartite graph.

\medskip

\noindent{\textbf{Theorem 1.3}} (Zhang and Lin \cite{ZL1}). Let $G$ be a connected balanced bipartite graph with order $2n$, where $n\geq3$ is an integer. If $\mu(G)\leq\mu(K_{n-1,n-2}\nabla K_{1,2})$, then $G$ has
a perfect matching unless $G=K_{n-1,n-2}\nabla K_{1,2}$.

\medskip

In this paper, we generalize Theorem 1.3 from a perfect matching to a matching-$k$-cover, and the following result is obtained.

\medskip

\noindent{\textbf{Theorem 1.4.}} Let $k\geq1$ be an integer, and let $G$ be a connected balanced bipartite graph of order $2n$ with $n\geq k+2$. If $\mu(G)\leq\mu(K_{k+1,1}\nabla K_{n-k-1,n-1})$, then $G$ contains a
matching-$k$-cover unless $K_{k+1,1}\nabla K_{n-k-1,n-1}$.

\section{Some preliminaries}

In this section, we give some lemmas to prove our main results. Ait Ferhat et al. \cite{AKSS} obtained a necessary and sufficient condition for the existence of a matching-$k$-cover in a graph for $k\geq2$.

\medskip

\noindent{\textbf{Lemma 2.1}} (Ait Ferhat et al. \cite{AKSS}). Let $k\geq2$ be an integer and $G$ be a connected graph. Then $G$ has a matching-$k$-cover if and only if
$$
|S|\leq k|N_G(S)|
$$
for any independent set $S$ of $G$.

\medskip

\noindent{\textbf{Lemma 2.2}} (Minc \cite{Mn}). Let $G$ be a connected graph with two nonadjacent vertices $u,v\in V(G)$. Then
$$
\mu(G)>\mu(G+uv),
$$
where $G+uv$ is the graph derived from $G$ by adding an edge to connect $u$ and $v$.

\medskip

The Wiener index of a connected graph $G$, denoted by $W(G)$, is defined as $W(G)=\sum\limits_{i<j}d_{ij}$. From the Rayleigh quotient \cite{HJ}, we easily get following lemma.

\medskip

\noindent{\textbf{Lemma 2.3.}} Let $G$ be a connected graph with $n$ vertices. Then
$$
\mu(G)=\max\limits_{X\neq\textbf{0}}\frac{X^{T}\mathcal{D}(G)X}{X^{T}X}\geq\frac{\textbf{1}^{T}\mathcal{D}(G)\textbf{1}}{\textbf{1}^{T}\textbf{1}}=\frac{2W(G)}{n},
$$
where $\textbf{1}=(1,1,\ldots,1)^{T}$.

\medskip

Let $M$ be a real matrix whose rows and columns are indexed by $N=\{1,2,\ldots,n\}$. Given a partition $\pi: N=N_1\cup N_2\cup\cdots\cup N_t$ of $N$, the matrix $M$ can be correspondingly written in block form as
\begin{align*}
M=\left(
  \begin{array}{cccc}
    M_{11} & M_{12} & \cdots & M_{1t}\\
    M_{21} & M_{22} & \cdots & M_{2t}\\
    \vdots & \vdots & \ddots & \vdots\\
    M_{t1} & M_{t2} & \cdots & M_{tt}\\
  \end{array}
\right),
\end{align*}
where $M_{ij}$ is the submatrix (block) of $M$ with rows indexed by $N_i$ and columns indexed by $N_j$. We denote by $q_{ij}$ the average row sum of $M_{ij}$. The matrix $M_{\pi}=(q_{ij})_{t\times t}$ is said to
be the quotient matrix of $M$ with respect to $\pi$. Assume that each row of every block $M_{ij}$ has the same sum. Then $\pi$ is called an equitable partition.

\medskip

\noindent{\textbf{Lemma 2.4}} (You et al. \cite{YYSX}). Let $M$ be a real symmetric matrix with an equitable partition $\pi$, and let $M_{\pi}$ be the corresponding quotient matrix. Then the eigenvalues of $M_{\pi}$
are also eigenvalues of $M$. Furthermore, if $M$ is nonnegative and irreducible, then the largest eigenvalues of $M$ and $M_{\pi}$ are equal.

\medskip

\noindent{\textbf{Lemma 2.5}} (Hall \cite{H}). Let $G$ be a bipartite graph with bipartition $(X,Y)$. Then $G$ admits a matching saturating $X$ if and only if
$$
|S|\leq|N_G(S)|
$$
for all $S\subseteq X$.

\section{The proof of Theorem 1.2}

\noindent{\it Proof of Theorem 1.2.} Suppose that $G$ has no matching-$k$-cover. Among all such graphs, select $G$ with minimum distance spectral radius. By Lemma 2.1, we have $|S|>k|N_G(S)|$ for some independent
set $S\subseteq V(G)$. Let $s=|S|$ and $p=|N_G(S)|$. Then $s\geq kp+1$

Let $G_1$ be derived from $G$ by adding all possible edges while keeping $S$ independent and keeping $N_G(S)$ as the neighborhood of $S$. Thus, we infer that $G_1=K_p\vee(sK_1\cup K_{n-s-p})$, $S=V(sK_1)$ is an
independent set of $G_1$ and $|S|>k|N_{G_1}(S)|$. Together with Lemma 2.1, $G_1$ contains no matching-$k$-cover. Notice that $G$ is a spanning subgraph of $G_1$. Then Lemma 2.2 gives $\mu(G)\geq\mu(G_1)$, with
equality if and only if $G=G_1$. According to the choice of $G$, we conclude $G=G_1$, and so
\begin{align}\label{eq:3.1}
G=K_p\vee(sK_1\cup K_{n-s-p}).
\end{align}

\noindent{\bf Claim 1.} $s=kp+1$.

\noindent{\it Proof.} Assume that $s\geq kp+2$. Select a subset $S_1\subseteq S$ with $|S_1|=kp+1$, and write $S_2=S\setminus S_1$. We create a graph $G_2$ from $G_1$ by adding edges in $G_1-S_1$ so that $G_2-S_1$
is a complete graph. Then
$G_2=K_p\vee((kp+1)K_1\cup K_{n-(k+1)p-1})$. Note that $S_1$ is an independent set of $G_2$ and $|N_{G_2}(S_1)|=p$. Hence, we admit $|S_1|=kp+1>k|N_{G_2}(S_1)|$. Together with Lemma 2.1, $G_2$ contains no
matching-$k$-cover. Since $G_1$ is connected and $G_2$ contains $G_1$ as a proper spanning subgraph, it follows from Lemma 2.2 that $\mu(G_1)>\mu(G_2)$. Recall that $G=G_1$. Hence, we infer $\mu(G)>\mu(G_2)$, which
contradicts the choice of $G$ as a counterexample with minimum distance spectral radius. Hence, $s=kp+1$. Claim 1 is proved. \hfill $\Box$

\medskip

Based on (\ref{eq:3.1}) and Claim 1, we conclude
$$
G=K_p\vee((kp+1)K_1\cup K_{n-(k+1)p-1}),
$$
where $n\geq(k+1)p+1$.

If $p=1$, then $G=K_1\vee((k+1)K_1\cup K_{n-k-2})$ and $\mu(G)=\mu(K_1\vee((k+1)K_1\cup K_{n-k-2})$. Observe that $K_1\vee((k+1)K_1\cup K_{n-k-2})$ contains no matching-$k$-cover. Hence, we get a contradiction. Next,
we consider $p\geq2$.

Let $G_*=K_1\vee((k+1)K_1\cup K_{n-k-2})$. For the partition $V(G_*)=V(K_1)\cup V((k+1)K_1)\cup V(K_{n-k-2})$, the quotient matrix of $\mathcal{D}(G_*)$ equals
\begin{align*}
B_*=\left(
  \begin{array}{ccc}
    0 & k+1 & n-k-2\\
    1 & 2k & 2n-2k-4\\
    1 & 2k+2 & n-k-3\\
  \end{array}
\right).
\end{align*}
The characteristic polynomial of $B_*$ is
\begin{align*}
f_{B_*}(x)=&x^{3}-(n+k-3)x^{2}+(2k^{2}+6k+9-(2k+5)n)x\\
&-(k+3)n+k^{2}+4k+5.
\end{align*}
Notice that the partition $V(G_*)=V(K_1)\cup V((k+1)K_1)\cup V(K_{n-k-2})$ is equitable. In terms of Lemma 2.4, the largest root of $f_{B_*}(x)=0$ equals $\mu(G_*)$. Let $\theta=\mu(G_*)$. According to Lemma 2.3,
$k\geq2$ and $n\geq(k+1)p+1\geq2k+3$, we obtain
\begin{align}\label{eq:3.2}
\theta=&\mu(G_*)\geq\frac{2W(G_*)}{n}\nonumber\\
=&\frac{n^{2}+(2k+1)n-k^{2}-5k-4}{n}\nonumber\\
=&\frac{n^{2}+kn+(k+1)n-k^{2}-5k-4}{n}\nonumber\\
\geq&\frac{n^{2}+kn+(k+1)(2k+3)-k^{2}-5k-4}{n}\nonumber\\
=&\frac{n^{2}+kn+k^{2}-1}{n}\nonumber\\
>&n+k.
\end{align}

Recall that $n\geq(k+1)p+1$. The following proof will be divided into three cases based on the value of $n$.

\noindent{\bf Case 1.} $n\geq(k+1)p+3$.

Recall that $G=K_p\vee((kp+1)K_1\cup K_{n-(k+1)p-1})$. Consider the partition $V(G)=V(K_p)\cup V((kp+1)K_1)\cup V(K_{n-(k+1)p-1})$, the corresponding quotient matrix of $\mathcal{D}(G)$ is
\begin{align*}
B=\left(
  \begin{array}{ccc}
    p-1 & kp+1 & n-(k+1)p-1\\
    p & 2kp & 2n-2(k+1)p-2\\
    p & 2kp+2 & n-(k+1)p-2\\
  \end{array}
\right).
\end{align*}
The characteristic polynomial of $B$ can be expressed as
\begin{align*}
f_B(x)=&x^{3}-(n+kp-3)x^{2}+((2k^{2}+3k)p^{2}+(3k+3)p+6-(2kp+5)n)x\\
&+(kp^{2}-(2k-1)p-4)n-k(k+1)p^{3}+(k+1)(2k-1)p^{2}+(4k+2)p+4.
\end{align*}
Note that the partition $V(G)=V(K_p)\cup V((kp+1)K_1)\cup V(K_{n-(k+1)p-1})$ is equitable. By Lemma 2.4, $\mu(G)$ is the largest root of $f_B(x)=0$.

Recall that $f_{B_*}(\theta)=0$. Then we possess
\begin{align}\label{eq:3.3}
f_B(\theta)=f_B(\theta)-f_{B_*}(\theta)=(p-1)g_1(\theta),
\end{align}
where $g_1(\theta)=-k\theta^{2}+((2k^{2}+3k)p+2k^{2}+6k+3-2kn)\theta+(kp-k+1)n-k(k+1)p^{2}+(k^{2}-1)p+k^{2}+4k+1$. The symmetry axis of $g_1(\theta)$ is $\theta=\frac{(2k^{2}+3k)p+2k^{2}+6k+3-2kn}{2k}$, and so
$g_1(\theta)$ is strictly decreasing for $\theta\geq\frac{(2k^{2}+3k)p+2k^{2}+6k+3-2kn}{2k}$. According to (\ref{eq:3.2}), $p\geq2$, $k\geq2$ and $n\geq(k+1)p+3$, we deduce
$$
\frac{(2k^{2}+3k)p+2k^{2}+6k+3-2kn}{2k}<n+k<\theta.
$$
Hence, we possess
\begin{align}\label{eq:3.4}
g_1(\theta)<&g_1(n+k)\nonumber\\
=&-k(n+k)^{2}+((2k^{2}+3k)p+2k^{2}+6k+3-2kn)(n+k)\nonumber\\
&+(kp-k+1)n-k(k+1)p^{2}+(k^{2}-1)p+k^{2}+4k+1\nonumber\\
=&-3kn^{2}+((2k^{2}+4k)p-2k^{2}+5k+4)n-k(k+1)p^{2}\nonumber\\
&+(2k^{3}+4k^{2}-1)p+k^{3}+7k^{2}+7k+1\nonumber\\
\leq&-3k((k+1)p+3)^{2}+((2k^{2}+4k)p-2k^{2}+5k+4)((k+1)p+3)\nonumber\\
&-k(k+1)p^{2}+(2k^{3}+4k^{2}-1)p+k^{3}+7k^{2}+7k+1\nonumber\\
=&-k^{2}(k+1)p^{2}+(-5k^{2}+3k+3)p+k^{3}+k^{2}-5k+13\nonumber\\
\leq&-4k^{2}(k+1)+2(-5k^{2}+3k+3)+k^{3}+k^{2}-5k+13\nonumber\\
=&-3k^{3}-13k^{2}+k+19\nonumber\\
<&0,
\end{align}
where the last three inequalities follow from $\frac{(2k^{2}+4k)p-2k^{2}+5k+4}{6k}<(k+1)p+3\leq n$, $p\geq2$ and $k\geq2$, respectively.

Applying (\ref{eq:3.3}), (\ref{eq:3.4}) and $p\geq2$, we conclude
$$
f_B(\theta)=(p-1)g_1(\theta)<0,
$$
which leads to $\mu(G)>\theta=\mu(G_*)=\mu(K_1\vee((k+1)K_1\cup K_{n-k-2}))$, which contradicts $\mu(G)\leq\mu(K_1\vee((k+1)K_1\cup K_{n-k-2}))$.

\noindent{\bf Case 2.} $n=(k+1)p+2$.

In this case, $G=K_p\vee(kp+2)K_1$. Based on the partition $V(G)=V(K_p)\cup V((kp+2)K_1)$, the quotient matrix of $\mathcal{D}(G)$ equals
\begin{align*}
M=\left(
  \begin{array}{cc}
    p-1 & kp+2\\
    p & 2kp+2\\
  \end{array}
\right).
\end{align*}
Its characteristic polynomial is
$$
f_M(x)=x^{2}-((2k+1)p+1)x+kp^{2}-2kp-2.
$$
Since the partition $V(G)=V(K_p)\cup V((kp+2)K_1)$ is equitable, it follows from Lemma 2.4 that $\mu(G)$ is the largest root of $f_M(x)=0$.

Recall that $f_{B_*}(\theta)=0$ and $n=(k+1)p+2$. Then we deduce
\begin{align}\label{eq:3.5}
\theta f_M(\theta)=&\theta f_M(\theta)-f_{B_*}(\theta)\nonumber\\
=&-(kp-k+2)\theta^{2}+(kp^{2}+(2k^{2}+5k+5)p-2k^{2}-2k-1)\theta\nonumber\\
&+(k+1)(k+3)p-k^{2}-2k+1\nonumber\\
<&-(kp-k+2)((k+1)p+k+2)^{2}\nonumber\\
&+(kp^{2}+(2k^{2}+5k+5)p-2k^{2}-2k-1)((k+1)p+k+2)\nonumber\\
&+(k+1)(k+3)p-k^{2}-2k+1\nonumber\\
=&-k^{2}(k+1)p^{3}+(k^{3}+2k^{2}+5k+3)p^{2}\nonumber\\
&+(k^{3}+4k^{2}+4k+4)p-k^{3}-5k^{2}-11k-9\nonumber\\
\triangleq&g_2(p),
\end{align}
where the inequality holds from $\frac{kp^{2}+(2k^{2}+5k+5)p-2k^{2}-2k-1}{2(kp-k+2)}<(k+1)p+k+2=n+k<\theta$.

\noindent{\bf Subcase 2.1.} $k\geq4$.

According to $p\geq2$ and $k\geq4$, we deduce
\begin{align*}
g_2'(p)=&-3k^{2}(k+1)p^{2}+2(k^{3}+2k^{2}+5k+3)p+k^{3}+4k^{2}+4k+4\\
\leq&-12k^{2}(k+1)+4(k^{3}+2k^{2}+5k+3)+k^{3}+4k^{2}+4k+4\\
=&-7k^{3}+24k+16\\
<&0,
\end{align*}
which implies that $g_2(p)$ is strictly decreasing for $p\geq2$, and so
\begin{align}\label{eq:3.6}
g_2(p)\leq&g_2(2)\nonumber\\
=&-8k^{2}(k+1)+4(k^{3}+2k^{2}+5k+3)\nonumber\\
&+2(k^{3}+4k^{2}+4k+4)-k^{3}-5k^{2}-11k-9\nonumber\\
=&-3k^{3}+3k^{2}+17k+11\nonumber\\
<&0.
\end{align}
In view of (\ref{eq:3.5}) and (\ref{eq:3.6}), we possess
$$
\theta f_M(\theta)<g_2(p)<0,
$$
which leads to $f_M(\theta)<0$, and so $\mu(G)>\theta=\mu(G_*)=\mu(K_1\vee((k+1)K_1\cup K_{n-k-2}))$, which contradicts $\mu(G)\leq\mu(K_1\vee((k+1)K_1\cup K_{n-k-2}))$.

\noindent{\bf Subcase 2.2.} $k=3$.

Recall that the largest roots of $f_M(x)=x^{2}-((2k+1)p+1)x+kp^{2}-2kp-2=0$ and $f_{B_*}(x)=x^{3}-(n+k-3)x^{2}+(2k^{2}+6k+9-(2k+5)n)x-(k+3)n+k^{2}+4k+5=0$ equal $\mu(G)$ and $\mu(G_*)$, respectively. If $p=2$
and $n=10$, then $f_M(x)=x^{2}-15x-2$, $f_{B_*}(x)=x^{3}-10x^{2}-65x-34$ and $f_{B_*}'(x)=3x^{2}-20x-65$. We can compute $\mu(G)=\mu(K_2\vee8K_1)=\frac{15+\sqrt{233}}{2}$,
$f_{B_*}(\mu(G))=f_{B_*}(\frac{15+\sqrt{233}}{2})=66+6\sqrt{233}>0$ and $f_{B_*}'(\mu(G))=f_{B_*}'(\frac{15+\sqrt{233}}{2})=\frac{257+25\sqrt{233}}{2}>0$. Hence, we deduce
$\mu(G)>\mu(G_*)=\mu(K_1\vee((k+1)K_1\cup K_{n-k-2}))$, which contradicts $\mu(G)\leq\mu(K_1\vee((k+1)K_1\cup K_{n-k-2}))$. If $p\geq3$, then $g_2(p)=-36p^{3}+63p^{2}+79p-114$, and so
$g_2'(p)=-108p^{2}+126p+79\leq-324p+126p+79=-198p+79<0$, which yields that $g_2(p)$ is strictly decreasing for $p\geq3$. Thus, we get
\begin{align}\label{eq:3.7}
g_2(p)\leq&g_2(3)\nonumber\\
=&-36\times3^{3}+63\times3^{2}+79\times3-114\nonumber\\
=&-282\nonumber\\
<&0.
\end{align}
From (\ref{eq:3.5}) and (\ref{eq:3.7}), we obtain
$$
\theta f_M(\theta)<g_2(p)<0,
$$
which leads to $f_M(\theta)<0$, and so $\mu(G)>\theta=\mu(G_*)=\mu(K_1\vee((k+1)K_1\cup K_{n-k-2}))$, which contradicts $\mu(G)\leq\mu(K_1\vee((k+1)K_1\cup K_{n-k-2}))$.

\noindent{\bf Subcase 2.3.} $k=2$.

Recall that the largest roots of $f_M(x)=x^{2}-((2k+1)p+1)x+kp^{2}-2kp-2=0$ and $f_{B_*}(x)=x^{3}-(n+k-3)x^{2}+(2k^{2}+6k+9-(2k+5)n)x-(k+3)n+k^{2}+4k+5=0$ equal $\mu(G)$ and $\mu(G_*)$, respectively. If
$p=2$ and $n=8$, then $f_M(x)=x^{2}-11x-2$, $f_{B_*}(x)=x^{3}-7x^{2}-43x-23$ and $f_{B_*}'(x)=3x^{2}-14x-43$. We can compute $\mu(G)=\mu(K_2\vee6K_1)=\frac{11+\sqrt{129}}{2}$,
$f_{B_*}(\mu(G))=f_{B_*}(\frac{11+\sqrt{129}}{2})=\frac{3+3\sqrt{129}}{2}>0$ and $f_{B_*}'(\mu(G))=f_{B_*}'(\frac{11+\sqrt{129}}{2})=\frac{135+19\sqrt{129}}{2}>0$. Thus, we infer
$\mu(G)>\mu(G_*)=\mu(K_1\vee((k+1)K_1\cup K_{n-k-2}))$, which contradicts $\mu(G)\leq\mu(K_1\vee((k+1)K_1\cup K_{n-k-2}))$. If $p\geq3$, then $g_2(p)=-12p^{3}+29p^{2}+36p-59$, and so
$g_2'(p)=-36p^{2}+58p+36\leq-108p+58p+36=-50p+36<0$, which implies that $g_2(p)$ is strictly decreasing for $p\geq3$. Thus, we deduce
\begin{align}\label{eq:3.8}
g_2(p)\leq&g_2(3)\nonumber\\
=&-12\times3^{3}+29\times3^{2}+36\times3-59\nonumber\\
=&-14\nonumber\\
<&0.
\end{align}
It follows from (\ref{eq:3.5}) and (\ref{eq:3.8}) that
$$
\theta f_M(\theta)<g_2(p)<0,
$$
which implies $f_M(\theta)<0$, and so $\mu(G)>\theta=\mu(G_*)=\mu(K_1\vee((k+1)K_1\cup K_{n-k-2}))$, which contradicts $\mu(G)\leq\mu(K_1\vee((k+1)K_1\cup K_{n-k-2}))$.

\noindent{\bf Case 3.} $n=(k+1)p+1$.

In this case, $G=K_p\vee(kp+1)K_1$. In view of the partition $V(G)=V(K_p)\cup V((kp+1)K_1)$, the quotient matrix of $\mathcal{D}(G)$ is
\begin{align*}
R=\left(
  \begin{array}{cc}
    p-1 & kp+1\\
    p & 2kp\\
  \end{array}
\right).
\end{align*}
Its characteristic polynomial is
$$
f_R(x)=x^{2}-((2k+1)p-1)x+kp^{2}-2kp-p.
$$
By lemma 2.4 and the equitable partition $V(G)=V(K_p)\cup V((kp+1)K_1)$, the largest root of $f_R(x)=0$ equals $\mu(G)$.

Recall that $f_{B_*}(\theta)=0$ and $n=(k+1)p+1$. Then we possess
\begin{align}\label{eq:3.9}
\theta f_R(\theta)=&\theta f_R(\theta)-f_{B_*}(\theta)\nonumber\\
=&-(kp-k+1)\theta^{2}+(kp^{2}+(2k^{2}+5k+4)p-2k^{2}-4k-4)\theta\nonumber\\
&+(k+1)(k+3)p-k^{2}-3k-2\nonumber\\
<&-(kp-k+1)((k+1)p+k+1)^{2}\nonumber\\
&+(kp^{2}+(2k^{2}+5k+4)p-2k^{2}-4k-4)((k+1)p+k+1)\nonumber\\
&+(k+1)(k+3)p-k^{2}-3k-2\nonumber\\
=&-k^{2}(k+1)p^{3}+(k^{3}+5k^{2}+7k+3)p^{2}\nonumber\\
&+(k^{3}+2k^{2}+2k+1)p-k^{3}-6k^{2}-12k-7\nonumber\\
\triangleq&g_3(p),
\end{align}
where the inequality occurs from $\frac{kp^{2}+(2k^{2}+5k+4)p-2k^{2}-4k-4}{2(kp-k+1)}<(k+1)p+k+1=n+k<\theta$.

\noindent{\bf Subcase 3.1.} $k\geq5$.

In terms of $p\geq2$ and $k\geq5$, we obtain
\begin{align*}
g_3'(p)=&-3k^{2}(k+1)p^{2}+2(k^{3}+5k^{2}+7k+3)p+k^{3}+2k^{2}+2k+1\\
\leq&-12k^{2}(k+1)+4(k^{3}+5k^{2}+7k+3)+k^{3}+2k^{2}+2k+1\\
=&-7k^{3}+10k^{2}+30k+13\\
<&0,
\end{align*}
which implies that $g_3(p)$ is strictly decreasing for $p\geq2$, and so
\begin{align}\label{eq:3.10}
g_3(p)\leq&g_3(2)\nonumber\\
=&-8k^{2}(k+1)+4(k^{3}+5k^{2}+7k+3)\nonumber\\
&+2(k^{3}+2k^{2}+2k+1)-k^{3}-6k^{2}-12k-7\nonumber\\
=&-3k^{3}+10k^{2}+20k+7\nonumber\\
<&0.
\end{align}
Using (\ref{eq:3.9}) and (\ref{eq:3.10}), we conclude
$$
\theta f_R(\theta)<g_3(p)<0,
$$
which implies $f_R(\theta)<0$, and so $\mu(G)>\theta=\mu(G_*)=\mu(K_1\vee((k+1)K_1\cup K_{n-k-2}))$, which contradicts $\mu(G)\leq\mu(K_1\vee((k+1)K_1\cup K_{n-k-2}))$.

\noindent{\bf Subcase 3.2.} $k=4$.

Recall that the largest roots of $f_R(x)=x^{2}-((2k+1)p-1)x+kp^{2}-2kp-p=0$ and $f_{B_*}(x)=x^{3}-(n+k-3)x^{2}+(2k^{2}+6k+9-(2k+5)n)x-(k+3)n+k^{2}+4k+5=0$ equal $\mu(G)$ and $\mu(G_*)$, respectively. If $p=2$
and $n=11$, then $f_R(x)=x^{2}-17x-2$, $f_{B_*}(x)=x^{3}-12x^{2}-78x-40$ and $f_{B_*}'(x)=3x^{2}-24x-78$. We can compute $\mu(G)=\mu(K_2\vee9K_1)=\frac{17+\sqrt{297}}{2}$,
$f_{B_*}(\mu(G))=f_{B_*}(\frac{17+\sqrt{297}}{2})=\frac{93+9\sqrt{297}}{2}>0$ and $f_{B_*}'(\mu(G))=f_{B_*}'(\frac{17+\sqrt{297}}{2})=\frac{315+27\sqrt{297}}{2}>0$. Hence, we infer
$\mu(G)>\mu(G_*)=\mu(K_1\vee((k+1)K_1\cup K_{n-k-2}))$, which contradicts $\mu(G)\leq\mu(K_1\vee((k+1)K_1\cup K_{n-k-2}))$. If $p\geq3$, then $g_3(p)=-80p^{3}+175p^{2}+105p-215$, and so
$g_3'(p)=-240p^{2}+350p+105\leq-720p+350p+105=-370p+105<0$, which implies that $g_3(p)$ is strictly decreasing for $p\geq3$. Thus, we obtain
\begin{align}\label{eq:3.11}
g_3(p)\leq&g_3(3)\nonumber\\
=&-80\times3^{3}+175\times3^{2}+105\times3-215\nonumber\\
=&-485\nonumber\\
<&0.
\end{align}
According to (\ref{eq:3.9}) and (\ref{eq:3.11}), we admit
$$
\theta f_R(\theta)<g_3(p)<0,
$$
which yields $f_R(\theta)<0$, and so $\mu(G)>\theta=\mu(G_*)=\mu(K_1\vee((k+1)K_1\cup K_{n-k-2}))$, which contradicts $\mu(G)\leq\mu(K_1\vee((k+1)K_1\cup K_{n-k-2}))$.

\noindent{\bf Subcase 3.3.} $k=3$.

Recall that the largest roots of $f_R(x)=x^{2}-((2k+1)p-1)x+kp^{2}-2kp-p=0$ and $f_{B_*}(x)=x^{3}-(n+k-3)x^{2}+(2k^{2}+6k+9-(2k+5)n)x-(k+3)n+k^{2}+4k+5=0$ equal $\mu(G)$ and $\mu(G_*)$, respectively. If $p=2$
and $n=9$, then $f_R(x)=x^{2}-13x-2$ and $f_{B_*}(x)=x^{3}-9x^{2}-54x-28$. We can calculate $\mu(G)=\mu(K_2\vee7K_1)=\frac{13+\sqrt{177}}{2}$ and $f_{B_*}(\mu(G))=f_{B_*}(\frac{13+\sqrt{177}}{2})=-20<0$, and so
$\mu(G)=\mu(K_2\vee7K_1)<\mu(G_*)=\mu(K_1\vee((k+1)K_1\cup K_{n-k-2}))$. Observe that $G=K_2\vee7K_1$ contains no matching-3-cover. Hence, we obtain a contradiction. If $p\geq3$, then
$g_3(p)=-36p^{3}+96p^{2}+52p-124$, and so $g_3'(p)=-108p^{2}+192p+52\leq-324p+192p+52=-132p+52<0$, which implies that $g_3(p)$ is strictly decreasing for $p\geq3$. Thus, we deduce
\begin{align}\label{eq:3.12}
g_3(p)\leq&g_3(3)\nonumber\\
=&-36\times3^{3}+96\times3^{2}+52\times3-124\nonumber\\
=&-76\nonumber\\
<&0.
\end{align}
Applying (\ref{eq:3.9}) and (\ref{eq:3.12}), we get
$$
\theta f_R(\theta)<g_3(p)<0,
$$
which leads to $f_R(\theta)<0$, and so $\mu(G)>\theta=\mu(G_*)=\mu(K_1\vee((k+1)K_1\cup K_{n-k-2}))$, which contradicts $\mu(G)\leq\mu(K_1\vee((k+1)K_1\cup K_{n-k-2}))$.

\noindent{\bf Subcase 3.4.} $k=2$.

Recall that the largest roots of $f_R(x)=x^{2}-((2k+1)p-1)x+kp^{2}-2kp-p=0$ and $f_{B_*}(x)=x^{3}-(n+k-3)x^{2}+(2k^{2}+6k+9-(2k+5)n)x-(k+3)n+k^{2}+4k+5=0$ equal $\mu(G)$ and $\mu(G_*)$, respectively. If $p=2$
and $n=7$, then $f_R(x)=x^{2}-9x-2$ and $f_{B_*}(x)=x^{3}-6x^{2}-34x-18$. We can calculate $\mu(G)=\mu(K_2\vee5K_1)=\frac{9+\sqrt{89}}{2}$ and $f_{B_*}(\mu(G))=f_{B_*}(\frac{9+\sqrt{89}}{2})=-\frac{69+5\sqrt{89}}{2}<0$,
and so $\mu(G)=\mu(K_2\vee5K_1)<\mu(G_*)=\mu(K_1\vee((k+1)K_1\cup K_{n-k-2}))$. Observe that $G=K_2\vee5K_1$ contains no matching-2-cover. Hence, we get a contradiction. If $p=3$ and $n=10$, then
$f_R(x)=x^{2}-14x+3$, $f_{B_*}(x)=x^{3}-9x^{2}-61x-33$ and $f_{B_*}'(x)=3x^{2}-18x-61$. We can calculate $\mu(G)=\mu(K_3\vee7K_1)=7+\sqrt{46}$, $f_{B_*}(\mu(G))=f_{B_*}(7+\sqrt{46})=-6+6\sqrt{46}>0$
and $f_{B_*}'(\mu(G))=f_{B_*}'(7+\sqrt{46})=98+24\sqrt{46}>0$. Hence, we conclude $\mu(G)>\mu(G_*)=\mu(K_1\vee((k+1)K_1\cup K_{n-k-2}))$, which contradicts $\mu(G)\leq\mu(K_1\vee((k+1)K_1\cup K_{n-k-2}))$.
If $p\geq4$, then $g_3(p)=-12p^{3}+45p^{2}+21p-63$, and so $g_3'(p)=-36p^{2}+90p+21\leq-144p+90p+21=-54p+21<0$, which implies that $g_3(p)$ is strictly decreasing for $p\geq4$. Thus, we have
\begin{align}\label{eq:3.13}
g_3(p)\leq&g_3(4)\nonumber\\
=&-12\times4^{3}+45\times4^{2}+21\times4-63\nonumber\\
=&-27\nonumber\\
<&0.
\end{align}
It follows from (\ref{eq:3.9}) and (\ref{eq:3.13}) that
$$
\theta f_R(\theta)<g_3(p)<0,
$$
which implies $f_R(\theta)<0$, and so $\mu(G)>\theta=\mu(G_*)=\mu(K_1\vee((k+1)K_1\cup K_{n-k-2}))$, which contradicts $\mu(G)\leq\mu(K_1\vee((k+1)K_1\cup K_{n-k-2}))$. This completes the proof of Theorem 1.2. \hfill $\Box$

\section{The proof of Theorem 1.4}

\noindent{\it Proof of Theorem 1.4.} Suppose that a connected balanced bipartite graph $G$ with bipartition $(A,B)$ contains no matching-$k$-cover, where $|A|=|B|=n$. Among all such graphs, select $G$ with minimum
distance spectral radius.

\medskip

\noindent{\bf Claim 2.} There exists a subset $S\subseteq A$ satisfying $|S|>k|N_G(S)|$.

\noindent{\it Proof.} For $k=1$, a matching-1-cover is precisely a perfect matching. Since $G$ contains no perfect matching, it follows from Lemma 2.5 that $|S|>|N_G(S)|=k|N_G(S)|$ for some $S\subseteq A$. Next, we
consider $k\geq2$. In terms of Lemma 2.1, we conclude
\begin{align}\label{eq:4.1}
|S_0|>k|N_G(S_0)|
\end{align}
for some independent set $S_0\subseteq V(G)$. Let $S_0=S\cup S'$, where $S\subseteq A$ and $S'\subseteq B$. Note that $G$ is bipartite. Then $N_G(S)\subseteq B$ and $N_G(S')\subseteq A$, and so
$|N_G(S_0)|=|N_G(S)|+|N_G(S')|$. Combining this with (\ref{eq:4.1}), we get
$$
|S|+|S'|=|S_0|>k|N_G(S_0)|=k(|N_G(S)|+|N_G(S')|),
$$
which implies that at least one of $|S|>k|N_G(S)|$ and $|S'|>k|N_G(S')|$ follows. Utilizing symmetry, we may let $|S|>k|N_G(S)|$. Claim 2 is proved. \hfill $\Box$

\medskip

Set $s=|S|$ and $p=|N_G(S)|$. Note that $G$ is connected and $|S|>k|N_G(S)|$ (see Claim 2). Then $p\geq1$ and $s\leq n-1$. Hence, $kp+1\leq s\leq n-1$. Note that there is no edge between $S$ and $B-N_G(S)$ in $G$.
In terms of Lemma 2.2 and the choice of $G$, we conclude $G=K_{s,p}\nabla K_{n-s,n-p}$. Since $s\geq kp+1$, $G=K_{s,p}\nabla K_{n-s,n-p}$ is a spanning subgraph of $G_1=K_{kp+1,p}\nabla K_{n-kp-1,n-p}$. Together
with Lemma 2.2, we infer
\begin{align}\label{eq:4.2}
\mu(G)\geq\mu(G_1),
\end{align}
where the equality occurs if and only if $G=G_1$. Recall that $G_1=K_{kp+1,p}\nabla K_{n-kp-1,n-p}$ and let $G_*=K_{k+1,1}\nabla K_{n-k-1,n-1}$. Now, we prove the following claim.

\medskip

\noindent{\bf Claim 3.} $\mu(G_1)\geq\mu(G_*)$ with equality if and only if $G_1=G_*$.

\noindent{\it Proof.} If $p=1$, then $G_1=K_{k+1,1}\nabla K_{n-k-1,n-1}=G_*$ and $\mu(G_1)=\mu(G_*)$. If $k=1$ and $n=p+2$, then $G_1=K_{p+1,p}\nabla K_{1,2}=K_{2,1}\nabla K_{p,p+1}=K_{k+1,1}\nabla K_{n-k-1,n-1}=G_*$
and $\mu(G_1)=\mu(G_*)$. We shall consider $p\geq2$ and $(k,p)\neq(1,n-2)$.

Recall that $G_1=K_{kp+1,p}\nabla K_{n-kp-1,n-p}$. The quotient matrix of $\mathcal{D}(G_1)$ in view of the partition $V(G_1)=S\cup(A-S)\cup N_{G_1}(S)\cup(B-N_{G_1}(S))$ equals
\begin{align*}
B_1=\left(
  \begin{array}{cccc}
    2kp & 2n-2kp-2 & p & 3n-3p\\
    2kp+2 & 2n-2kp-4 & p & n-p\\
    kp+1 & n-kp-1 & 2p-2 & 2n-2p\\
    3kp+3 & n-kp-1 & 2p & 2n-2p-2\\
  \end{array}
\right).
\end{align*}
The characteristic polynomial of $B_1$ can be written as
\begin{align*}
\varphi_{B_1}(x)=&x^{4}+(8-4n)x^{3}+(3n^{2}-8kpn-32n+8kp^{2}+8p+24)x^{2}\\
&+(8kpn^{2}+20n^{2}-8k^{2}p^{2}n-48kpn-88n+8k^{2}p^{3}-8kp^{3}+48kp^{2}\\
&-8p^{2}+40p+32)x-12kp^{2}n^{2}+16kpn^{2}-12pn^{2}+28n^{2}\\
&+12k^{2}p^{3}n+12kp^{3}n-16k^{2}p^{2}n+24kp^{2}n+12p^{2}n-64kpn\\
&+12pn-80n-12k^{2}p^{4}+16k^{2}p^{3}-40kp^{3}+64kp^{2}-28p^{2}+48p+16.
\end{align*}
Using Lemma 2.4 and the equitable partition $V(G_1)=S\cup(A-S)\cup N_{G_1}(S)\cup(B-N_{G_1}(S))$, the largest root of $\varphi_{B_1}(x)=0$ is equal to $\mu(G_1)$.

Recall that $G_*=K_{k+1,1}\nabla K_{n-k-1,n-1}$. The quotient matrix of $\mathcal{D}(G_*)$ based on the partition $V(G_*)=S\cup(A-S)\cup N_{G_*}(S)\cup(B-N_{G_*}(S))$ is
\begin{align*}
B_*=\left(
  \begin{array}{cccc}
    2k & 2n-2k-2 & 1 & 3n-3\\
    2k+2 & 2n-2k-4 & 1 & n-1\\
    k+1 & n-k-1 & 0 & 2n-2\\
    3k+3 & n-k-1 & 2 & 2n-4\\
  \end{array}
\right).
\end{align*}
Its characteristic polynomial is
\begin{align*}
\varphi_{B_*}(x)=&x^{4}+(8-4n)x^{3}+(3n^{2}-8kn-32n+8k+32)x^{2}\\
&+(8kn^{2}+20n^{2}-8k^{2}n-48kn-88n+8k^{2}+40k+64)x\\
&+4kn^{2}+16n^{2}-4k^{2}n-28kn-56n+4k^{2}+24k+36.
\end{align*}
By virtue of Lemma 2.4 and the equitable partition $V(G_*)=S\cup(A-S)\cup N_{G_*}(S)\cup(B-N_{G_*}(S))$, the largest root of $\varphi_{B_*}(x)=0$ equals $\mu(G_*)$. Let $\beta=\mu(G_*)=\mu(K_{k+1,1}\nabla K_{n-k-1,n-1})$.
In view of Lemma 2.3, $p\geq2$ and $n\geq kp+2\geq2k+2$, we possess
\begin{align}\label{eq:4.3}
\beta=&\mu(G_*)\geq\frac{2W(G_*)}{2n}\nonumber\\
=&\frac{3n^{2}+2kn-2k-2}{n}\nonumber\\
=&\frac{3n^{2}+(2k-1)n+n-2k-2}{n}\nonumber\\
\geq&3n+2k-1.
\end{align}

Note that $\varphi_{B_*}(\beta)=0$. Then we obtain
\begin{align}\label{eq:4.4}
\varphi_{B_1}(\beta)=\varphi_{B_1}(\beta)-\varphi_{B_*}(\beta)=(p-1)\psi(\beta),
\end{align}
where $\psi(\beta)=(-8kn+8kp+8k+8)\beta^{2}+(8kn^{2}-8k^{2}pn-8k^{2}n-48kn+8k^{2}p^{2}-8kp^{2}+8k^{2}p+40kp-8p+40k+32)\beta-12kpn^{2}+4kn^{2}-12n^{2}+12k^{2}p^{2}n+12kp^{2}n-4k^{2}pn+36kpn+12pn-4k^{2}n-28kn+24n-12k^{2}p^{3}
+4k^{2}p^{2}-40kp^{2}+4k^{2}p+24kp-28p+4k^{2}+24k+20$. In view of (\ref{eq:4.3}), $k\geq1$, $p\geq2$, $n\geq kp+2$ and $(k,p)\neq(1,n-2)$, we deduce
\begin{align}\label{eq:4.5}
&\frac{8kn^{2}-8k^{2}pn-8k^{2}n-48kn+8k^{2}p^{2}-8kp^{2}+8k^{2}p+40kp-8p+40k+32}{2(8kn-8kp-8k-8)}\nonumber\\
& \ <3n+2k-1\leq\beta.
\end{align}
Note that the symmetry axis of $\psi(\beta)$ is
$$
\beta=\frac{8kn^{2}-8k^{2}pn-8k^{2}n-48kn+8k^{2}p^{2}-8kp^{2}+8k^{2}p+40kp-8p+40k+32}{2(8kn-8kp-8k-8)},
$$
which implies that $\psi(\beta)$ is strictly decreasing for
$$
\beta\geq\frac{8kn^{2}-8k^{2}pn-8k^{2}n-48kn+8k^{2}p^{2}-8kp^{2}+8k^{2}p+40kp-8p+40k+32}{2(8kn-8kp-8k-8)}.
$$
Combining this with (\ref{eq:4.5}), we obtain
\begin{align}\label{eq:4.6}
\psi(\beta)\leq&\psi(3n+2k-1)\nonumber\\
=&-48kn^{3}-(24k^{2}p-60kp+104k^{2}+28k-60)n^{2}\nonumber\\
&+(36k^{2}p^{2}-12kp^{2}-16k^{3}p+124k^{2}p+108kp-12p-48k^{3}+36k^{2}+180k+72)n\nonumber\\
&-12k^{2}p^{3}+16k^{3}p^{2}-20k^{2}p^{2}-32kp^{2}+48k^{3}p+44k^{2}p\nonumber\\
&-24kp-20p+32k^{3}+84k^{2}+24k-4\nonumber\\
\triangleq&h(n).
\end{align}

If $k=1$, then it follows from $p\geq2$ and $n\geq p+3$ that
\begin{align*}
h(n)=&-48n^{3}+(36p-72)n^{2}+(24p^{2}+204p+240)n-12p^{3}-36p^{2}+48p+136\\
\leq&-48n^{2}(p+3)+(36p-72)n^{2}+(24p^{2}+204p+240)n-12p^{3}-36p^{2}+48p+136\\
=&-(12p+216)n^{2}+(24p^{2}+204p+240)n-12p^{3}-36p^{2}+48p+136\\
\leq&-(12p+216)(p+3)^{2}+(24p^{2}+204p+240)(p+3)-12p^{3}-36p^{2}+48p+136\\
=&-48p^{2}-504p-1088\\
<&0.
\end{align*}

If $k\geq2$, then it follows from $p\geq2$ and $n\geq kp+2$ that
\begin{align*}
h(n)\leq&-48k(kp+2)^{3}-(24k^{2}p-60kp+104k^{2}+28k-60)(kp+2)^{2}\\
&+(36k^{2}p^{2}-12kp^{2}-16k^{3}p+124k^{2}p+108kp-12p-48k^{3}+36k^{2}+180k+72)(kp+2)\\
&-12k^{2}p^{3}+16k^{3}p^{2}-20k^{2}p^{2}-32kp^{2}+48k^{3}p+44k^{2}p\\
&-24kp-20p+32k^{3}+84k^{2}+24k-4\\
=&-(72k^{4}-96k^{3}+24k^{2})p^{3}-(120k^{4}+272k^{3}-460k^{2}+68k)p^{2}\\
&-(48k^{4}+364k^{3}+312k^{2}-744k+44)p-64k^{3}-260k^{2}-112k+380\\
\leq&-8(72k^{4}-96k^{3}+24k^{2})-4(120k^{4}+272k^{3}-460k^{2}+68k)\\
&-2(48k^{4}+364k^{3}+312k^{2}-744k+44)-64k^{3}-260k^{2}-112k+380\\
=&-1152k^{4}-1112k^{3}+764k^{2}+1104k+292\\
<&0.
\end{align*}

From the above discussion, we deduce $h(n)<0$. Combining this with (\ref{eq:4.4}), (\ref{eq:4.6}) and $p\geq2$, we conclude
$$
\varphi_{B_1}(\beta)=(p-1)\psi(\beta)\leq(p-1)h(n)<0,
$$
which leads to $\mu(G_1)>\beta=\mu(G_*)$. Claim 3 is proved. \hfill $\Box$

In view of (\ref{eq:4.2}), Claim 3 and $G_*=K_{k+1,1}\nabla K_{n-k-1,n-1}$, we obtain $\mu(G)\geq\mu(K_{k+1,1}\nabla K_{n-k-1,n-1})$ with equality if and only if $G=K_{k+1,1}\nabla K_{n-k-1,n-1}$. Together with
$\mu(G)\leq\mu(K_{k+1,1}\nabla K_{n-k-1,n-1})$, we deduce $G=K_{k+1,1}\nabla K_{n-k-1,n-1}$. Observe that $K_{k+1,1}\nabla K_{n-k-1,n-1}$ contains no matching-$k$-cover. Hence, we obtain a contradiction. Theorem
1.4 is proved. \hfill $\Box$

\medskip

\section*{Declaration of competing interest}

The authors declares that they have no known competing financial interests or personal relationships that could have appeared to influence the work
reported in this paper.

\section*{Data availability}

No data was used for the research described in the article.

\section*{AI Contribution}

No use of AI tools were made in the preparation of this article.

\section*{Acknowledgments}

This work was supported by the Natural Science Foundation of Jiangsu Province (Grant No. BK20241949).

\end{document}